\documentclass[12pt]{amsart}
\usepackage[english]{babel}
\usepackage{pgf}
\usepackage[utf8]{inputenc}
\usepackage[centering, margin={1in, 0.5in}, includeheadfoot]{geometry}
\usepackage{mathtools}
\usepackage[normalem]{ulem}
\usepackage{array}
\usepackage{tabularx}
\usepackage{graphicx}
\usepackage{amsmath}
\usepackage{amssymb}
\usepackage{amsthm}
\usepackage{enumerate}
\usepackage{tikz}
\usetikzlibrary{arrows}
\usepackage{tkz-euclide}
\usepackage{pgfplots}
\usepackage{color}
\usepackage{xcolor}
\definecolor{myred}{rgb}{0.2,0,0}
\definecolor{myblue}{rgb}{0,0,0.6}
\definecolor{mygreen}{rgb}{0,0.2,0}
\usepackage[colorlinks=true,linkcolor=myred,citecolor=myblue,urlcolor=mygreen]{hyperref}
\usepackage{enumitem}
\usepackage{bm}
\usepackage{bbm}
\usetikzlibrary{shapes,shapes.geometric,arrows,fit,calc,positioning,arrows,automata,snakes,}

\usepackage{scalerel}

\numberwithin{equation}{section}

\allowdisplaybreaks

\newcommand{\N}{\mathbb{N}}

\newcommand{\R}{\mathbb{R}}

\renewcommand{\P}{\mathbb{P}}

\newcommand{\comment}[1]{}

\newcommand{\A}{\mathcal{A}}

\DeclareMathOperator{\eps}{\epsilon}

\newcommand{\norm}[1]{\left\| #1 \right\|}

\renewcommand{\le}{\operatorname{\leqslant}}
\renewcommand{\ge}{\operatorname{\geqslant}}
\renewcommand{\leq}{\operatorname{\leqslant}}
\renewcommand{\geq}{\operatorname{\geqslant}}

\newtheorem{theorem}{Theorem}[section]
\newtheorem{lemma}[theorem]{Lemma}

\newtheorem{proposition}[theorem]{Proposition}

\newcounter{Cequ}
\newcounter{Caux}

\theoremstyle{definition}

\newtheorem*{definition*}{Definition} 

\theoremstyle{remark}
\newtheorem*{remark}{Remark}

\tikzset{
	state/.style={draw,ellipse}
}

\usepackage{xparse,etoolbox}

\let\standardsum\sum
\RenewDocumentCommand{\sum}{e{_^}}{
    \ifstrequal{#2}{*}
        {\mathchoice
            {\sideset{}{^*}\standardsum
             \IfNoValueF{#1}{_{#1}}}
            {\standardsum\IfNoValueF{#1}{_{#1}}^*}
            {\standardsum\IfNoValueF{#1}{_{#1}}^*}
            {\standardsum\IfNoValueF{#1}{_{#1}}^*}}
        {\standardsum
         \IfNoValueF{#1}{_{#1}}
         \IfNoValueF{#2}{^{#2}}}
}

\begin{document}
	\selectlanguage{english}
	\title{Local theorem for primes in several bases}

\author[C. M\"ullner]{Clemens M\"ullner}
\address{Institute of Discrete Mathematics and Geometry, TU Wien, Austria}
\email{clemens.muellner@tuwien.ac.at}

\author[A. Shubin]{Andrei Shubin}
\address{Institute of Analysis and Number Theory,
TU Graz, Austria}
\email{andrei.shubin@tugraz.at}

	\begin{abstract} 

     Let $s_q(n)$ denote the sum of the digits of $n$ in base $q$. We prove joint local central limit theorems for integers and primes satisfying $r$ simultaneous restrictions of the form
    \[
        s_{q_1}(n)=k_1,\quad \ldots,\quad s_{q_r}(n)=k_r
    \] for pairwise coprime bases $q_1, \ldots, q_r$ uniformly in the admissible values of $k_1,\ldots,k_r$. For integers, this extends the result of Drmota for two bases; for primes, it extends one of the results in our recent work. The new argument is a combination of the minor arc bound from our previous work and an idea suggested by GPT-6.2 Astra, which simplifies the computation of the moments on the major arcs: instead of handling all the frequencies of the form $\alpha_i q_i^{-s_i}$ simultaneously, as in several earlier works, we arrange them in essentially increasing order and analyze every pair of close frequencies separately while essentially removing all others from a small neighbourhood via a Taylor expansion. This essentially reduces the problem to the two-base case.

    \end{abstract}

		\maketitle

\section{Introduction}

\subsection{Main results}
Let $s_q(n)$ denote the sum of the digits of $n$ in base $q\geq 2$. The distribution of sums of digits and of more general $q$-additive functions is a subject of interest in many classical and recent works. One natural question is to
estimate the proportion of integers in a given set whose sum of digits takes a prescribed value. More precisely, for an infinite set $\mathcal A\subseteq\N$, put $\mathcal A(x):=\#(\mathcal A\cap[1,x])$ and consider
\[
    \frac{1}{\mathcal A(x)}
    \#\Big\{n\in\mathcal A\cap[1,x]:s_q(n)=k\Big\}.
\]
For generic sets $\mathcal A$, this quantity is easier to evaluate when $k$ is close to the mean of $s_q(n)$. The question has a natural multivariate analogue: given $r\geq 1$ and pairwise coprime bases $q_1,\ldots,q_r\geq 2$, evaluate
\begin{equation}\label{original_quantity}
    \frac{1}{\mathcal A(x)}
    \#\Big\{n\in\mathcal A\cap[1,x]:
        s_{q_1}(n)=k_1,\ \ldots,\ s_{q_r}(n)=k_r\Big\}.
\end{equation}
The second problem is considerably harder. The most studied examples in the literature are $\mathcal A = \N$ and $\A = \P$, where $\P$ is the set of primes. Usually, one can expect a Gaussian law in~\eqref{original_quantity} due to the fact that, for an integer chosen uniformly from $0\leq n<q^m$, the $m$ base-$q$ digits are independent and uniformly distributed on $\{0,\ldots,q-1\}$, and the digits in pairwise coprime bases are expected to be independent.

The case $\mathcal A=\N$ and $r=1$ is classical; see, for example,~\cite{DG98}. An asymptotic formula for~\eqref{original_quantity} when $\mathcal A=\N$ and $r=2$ was established by Drmota~\cite[Theorem~4]{Drmota_01}. Next, Drmota, Mauduit, and Rivat~\cite{DMR_09} proved the formula for $\A = \P$ and $r=1$. In~\cite[Theorem~1.5]{MS26}, we solved the case $\A = \P$ and $r=2$ as an application of our minor arc bound over primes.

The goal of this paper is to compute~\eqref{original_quantity} for
\textit{arbitrary} fixed $r$, both for integers and for primes. Throughout, $q_1,\ldots,q_r\geq 2$ are fixed pairwise coprime integers. Put
\[
    d_i=q_i-1,\qquad Q_0=\operatorname{lcm}(d_1,\ldots,d_r),\qquad
    \mu_q=\frac{q-1}{2},\qquad \sigma_q^2=\frac{q^2-1}{12}.
\]
Our main results are the following two theorems.

\begin{theorem}\label{thm_integers}
    Uniformly for integers $k_1,\ldots,k_r\geq 0$ satisfying
    $k_i\equiv k_j \bmod \gcd(d_i,d_j)$ for $1\leq i<j\leq r$,
    one has, as $x\to\infty$,
    \begin{multline*}
        \#\Big\{1\leq n\leq x:s_{q_i}(n)=k_i\ (1\leq i\leq r)\Big\}
        \\ =
        x\frac{\prod_{i=1}^r d_i}{Q_0}
        \prod_{i=1}^r
        \frac{\exp(
            -\frac{(k_i-\mu_{q_i}\log_{q_i}x)^2}
                    {2\sigma_{q_i}^2\log_{q_i}x})}
             {\sqrt{2\pi\sigma_{q_i}^2\log_{q_i}x}}
        +O\bigg(\frac{x (\log \log x)^{(27+r)/2}}{(\log x)^{(r+1)/2}}\bigg).
    \end{multline*}
\end{theorem}

\begin{theorem}\label{thm_primes}
    Uniformly for integers $k_1,\ldots,k_r\geq 0$ satisfying
    $\gcd(k_i,d_i)=1$ for $1\leq i\leq r$ and
    $k_i\equiv k_j \bmod \gcd(d_i,d_j)$ for $1\leq i<j\leq r$,
    one has, as $x\to\infty$,
    \begin{multline*}
        \#\Big\{p\leq x:s_{q_i}(p)=k_i\ (1\leq i\leq r)\Big\}
        \\ =
        \pi(x)\frac{\prod_{i=1}^r d_i}{\varphi(Q_0)}
        \prod_{i=1}^r
        \frac{\exp(
            -\frac{(k_i-\mu_{q_i}\log_{q_i}x)^2}
                    {2\sigma_{q_i}^2\log_{q_i}x})}
             {\sqrt{2\pi\sigma_{q_i}^2\log_{q_i}x}}
        +O\bigg(\frac{\pi(x) (\log \log x)^{(27+r)/2}}{(\log x)^{(r+1)/2}}\bigg).
    \end{multline*}
\end{theorem}

\begin{remark}
The main terms in the above theorems give asymptotic formulas when $k_1,\ldots,k_r$ do not deviate from their respective means by more than $c\sqrt{\log x\,\log\log x}$, where $c>0$ is a sufficiently small constant.

We note that, unlike the error terms in~\cite[Theorem~4]{Drmota_01} and~\cite[Theorem~1.5]{MS26}, these error terms are nearly optimal: as we show at the end of the paper, the power of $\log x$ cannot be improved in either error term uniformly in $k_1,\ldots,k_r$ without modifying the main term. We did not try, however, to optimize the powers of $\log\log x$.
\end{remark}

\begin{remark}
    With the same approach, similar results can likely be
    established for non-constant integer-valued strongly
    $q_i$-additive functions, subject to suitable congruence
    conditions. In this work, we restrict ourselves to sums
    of digits.
\end{remark}


\subsection{Proof ideas}

The starting point is the circle method, which reduces the problem to estimating sums of the form
\begin{equation}\label{main_sum}
    \sum_{\substack{n\in\mathcal A \\ n \le x}}
    e\Big(\sum_{i=1}^r\alpha_i\big(s_{q_i}(n)-k_i\big)\Big),
\end{equation}
with $\alpha_i\in\mathbb T$; see~\eqref{circle_method}. When at least one of the $\alpha_i$ is far from all rationals of the form $\frac{a}{q_i-1}$, we are on the minor arcs, where we apply the bounds from~\cite[Proposition~3]{Drmota_01} for integers and from~\cite[Proposition~8.1]{MS26} for primes (see Proposition~\ref{minor_arcs_prop} below).

The main work is therefore to evaluate~\eqref{main_sum} when $\bm{\alpha}:=(\alpha_1,\ldots,\alpha_r)$ lies on the major arcs. By a standard argument, we can restrict the sum to the residue class $a_0\bmod Q_0$, thereby reducing the analysis to a single arc around $\bm{\alpha}=\bm 0$. Roughly speaking, one can think of this arc as the region $|\alpha_i|\ll(\log x)^{-1/2}$ for all $i$. Next, we remove the lowest and highest digits of $n$ in each base at a negligible cost and compare the truncated sums $s_{q_i}^{\ast}(n)$ of the remaining digits with sums of independent uniformly distributed digits. The idea is to show that the exponential sum involving the truncated sums of digits is approximated by its expected value in the random model:
\begin{equation}\label{rough_goal}
    \frac{1}{\mathcal A(x;a_0,Q_0)} \sum_{\substack{n\in\mathcal A \cap [1, x] \\n\equiv a_0\bmod Q_0}}
    e\Big(\sum_{i=1}^r\alpha_i s_{q_i}^{\ast}(n)\Big)
    =
    \prod_{i=1}^r
        \bigg(\frac1{q_i}\sum_{a=0}^{q_i-1}e(\alpha_i a)\bigg)^{L_i} + o(1),
\end{equation}
where $L_i\asymp\log x$ is the number of retained digit positions in base $q_i$ and $\mathcal A(x;a_0,Q_0)$ is the number of $n\in\mathcal A \cap [1, x]$ satisfying $n\equiv a_0\bmod Q_0$. See Lemma~\ref{central_digits_major_arc} for the precise statement.

A direct approach to~\eqref{rough_goal}, used in several previous works, including that of Drmota~\cite{Drmota_01}, is to compare the moments arising in the Taylor expansion of the exponential function. Expanding these moments and replacing the digit indicators by their Fourier series leads to sums of the form
\begin{equation}\label{expsum_main}
    \sum_{\substack{n\in\mathcal A \cap [1, x]\\n\equiv a_0\bmod Q_0}}
    e(n\theta),
    \qquad
    \theta=\sum_{i=1}^r\sum_{j\in\mathcal B_i}
        \frac{h_{j,i}}{q_i^{j+1}},
\end{equation}
where $\mathcal B_i$ consists of the digit positions $j$ occurring in base $q_i$, and the Fourier series can be truncated at, say, $|h_{j,i}|\ll\exp((\log\log x)^3)$. The main difficulty is to show that $|\theta|$ is not too small whenever $\theta\ne0$. In the direct approach, one groups the frequencies $h_{j,i}q_i^{-j-1}$ by base. When there are at most two different bases, the required lower bound for $|\theta|$ can be obtained as a consequence of Baker's theorem; see~\cite[Corollary~5]{Drmota_01} and~\cite[Lemma~8.3]{MS26}. Roughly speaking, in this case one obtains
\[
    |\theta|\ge \frac{f(x)}{x}
    \qquad\text{whenever}\quad \theta\ne0,
\]
for some sufficiently rapidly growing function $f(x)$, such as a large power of $\log x$, which is enough to obtain the required cancellation in~\eqref{expsum_main}. For three or more different bases, however, the above consequence of Baker's theorem no longer applies directly.

A possible substitute is a result of Evertse~\cite[Theorem~2]{Evertse1984} on sums of $S$-units. For instance, for three pairwise coprime bases, it gives
\[
    \bigg|\sum_{i=1}^3\frac{h_i}{q_i^{j_i+1}}\bigg|
    \gg_{\eps,\bm q}
    x^{-\eps}
    \max_{1\le i\le3}\frac{|h_i|}{q_i^{j_i+1}},
\]
for any fixed $\eps>0$, provided that
$1\le |h_i|\le\exp((\log\log x)^3)$,
$q_i\nmid h_i$ and $q_i^{j_i+1}\le x$.
To obtain the required cancellation from such a bound, one would have to remove a positive proportion of the highest digits in each base. Combined with a suitable estimate for the contribution of the removed digits, this approach already suffices to extend Drmota's result to arbitrarily many bases, but does not yield an error term as strong as that in Theorem~\ref{thm_integers}.

The idea of our proof is to compare the sums of digits with their random model one digit position at a time rather than all at once. List all the retained digit positions as pairs $(j_1,i_1),\ldots,(j_M,i_M)$ in decreasing order of their denominators $q_{i_m}^{j_m+1}$. Let $\eps_{j,i}(n)$ be the $j$-th digit of $n$ in base $q_i$. Put
\[
    y_m(n):=\alpha_{i_m}
        \big(\eps_{j_m,i_m}(n)-\mu_{i_m}\big),
    \qquad
    \phi_i:=\frac1{q_i}\sum_{a=0}^{q_i-1}
        e\big(\alpha_i(a-\mu_i)\big),
\]
where $\mu_i:=\mu_{q_i}$.
At each step $1\le m\le M$, we estimate the difference $|P_m-P_{m-1}|$, where, for $0\le m\le M$, we put
\[
    P_m:=
    \frac{1}{\mathcal A(x;a_0,Q_0)}
    \sum_{\substack{n\in\mathcal A \cap [1, x]\\n\equiv a_0\bmod Q_0}}
        e\Big(\sum_{v=1}^m y_v(n)\Big)
    \prod_{v=m+1}^M\phi_{i_v}.
\]
Thus, $P_0$ corresponds to the independent random model, while $P_M$ corresponds to the actual sums of digits, both centered and normalized as above. By telescoping, we have
\[
    |P_M-P_0|\le\sum_{m=1}^M|P_m-P_{m-1}|.
\]
We can therefore estimate the differences $P_m-P_{m-1}$ separately. The key observation is that, at each step, we only need a Diophantine lower bound involving \textit{at most two} different bases. The goal is then to show that the sum of the resulting errors is sufficiently small for~\eqref{rough_goal} to hold.

Let $D_m=q_{i_m}^{j_m+1}$ be the denominator at step $m$, and set $T:=(\log\log x)^6$. We split the phase of the preceding digits into two sums:
\[
    S_{\rm near}(n):=
        \sum_{\substack{v<m\\D_v\le D_me^T}}y_v(n),
    \qquad
    S_{\rm far}(n):=
        \sum_{\substack{v<m\\D_v>D_me^T}}y_v(n).
\]
We can then write
\[
    P_m-P_{m-1}
    =
    \Big(\prod_{v=m+1}^M\phi_{i_v}\Big)
    \frac{1}{\mathcal A(x;a_0,Q_0)}
    \sum_{\substack{n\in\mathcal A \cap [1, x] \\n\equiv a_0\bmod Q_0}}
        e\big(S_{\rm far}(n)\big)e\big(S_{\rm near}(n)\big)
        g_{i_m}\big(\eps_{j_m,i_m}(n)\big),
\]
where $g_i(a):=e(\alpha_i(a-\mu_i))-\phi_i$ satisfies $|g_i(a)|\ll|\alpha_i|$, and the product of the $\phi_{i_v}$ has modulus at most~$1$. There are only $O(T)$ ``near'' positions, so $|S_{\rm near}|\ll T\max_i|\alpha_i|$. To handle these positions, we use the Taylor expansion
\begin{equation}\label{Taylor_constant}
    e(S_{\rm near})
    =1+2\pi iS_{\rm near}+O(|S_{\rm near}|^2).
\end{equation}
The total contribution of the quadratic remainder over all steps $m$ is $\ll MT^2(\max_i|\alpha_i|)^3$, which is negligible. It therefore remains to estimate the contributions of the constant and linear terms in~\eqref{Taylor_constant}. The linear term involves the expression
\[
    S_{\rm near}(n)e(S_{\rm far}(n))
        g_{i_m}\big(\eps_{j_m,i_m}(n)\big).
\]
Expanding $S_{\rm near}(n)$ gives a sum over individual ``near'' positions, with each summand of the form
\[
    y_v(n)e(S_{\rm far}(n))
        g_{i_m}\big(\eps_{j_m,i_m}(n)\big).
\]
The constant term is treated similarly, with the factor $y_v(n)$ omitted.

Finally, expanding $e(S_{\rm far}(n))$ into a Taylor series and then expanding the resulting digit functions into Fourier series leads once again to sums of the form~\eqref{expsum_main}, now with frequencies of the form
\[
    \theta=\frac{h}{D_m}+\frac{h'}{D_v}+\theta_{\rm far},
\]
where the second fraction is omitted in the case of the constant term. Since $g_{i_m}$ has mean zero, its zero Fourier coefficient vanishes, and hence we may assume that $h\ne0$. The first two fractions correspond to at most two different bases, so we can again apply the consequence of Baker's theorem to obtain a lower bound for
$|\frac{h}{D_m}+\frac{h'}{D_v}|$
when the bases are different, while an elementary argument suffices when they coincide. By the choice of the ``far'' positions, their combined contribution $|\theta_{\rm far}|$ is considerably smaller than this lower bound. We can then complete the proof using standard estimates for the exponential sums in~\eqref{expsum_main}.

\subsection*{Acknowledgements}

    This research was funded in whole or in part by the Austrian Science Fund (FWF).  
    The second author was supported by the project 10.55776/ESP531. 

\subsection*{Declaration of AI use}

The main idea behind the major arc analysis, which allowed us to prove our results for an arbitrary number of bases, emerged from a series of conversations with GPT-6 and GPT-6.2 Astra. In the case of primes, the necessary minor arc bound was obtained in our previous work~\cite{MS26}, in which all the main ideas were our own.


\section{The proof}

We focus on the proof of Theorem~\ref{thm_primes}. The proof of Theorem~\ref{thm_integers} is almost identical, and we outline the differences at the end of this section.

We denote vectors by bold letters. In particular, we write $\bm{\alpha}=(\alpha_1,\ldots,\alpha_r)$, $\bm{k}=(k_1,\ldots,k_r)$ and $\bm{s}(n)=(s_{q_1}(n),\ldots,s_{q_r}(n))$. Similarly, $\bm{s}^{\ast}(n)$ denotes the vector of truncated sums of digits. Finally, $\bm{x}\cdot\bm{y}$ denotes the inner product of $\bm{x}$ and $\bm{y}$.

First, put
\[
    S(x):=\#\Big\{p\le x:s_{q_i}(p)=k_i\ (1\le i\le r)\Big\}.
\]
As usual, we express this quantity as an integral:
\begin{equation}\label{circle_method}
    S(x)=\int_{[0,1]^r}\sum_{p\le x}
    e\Big(\bm{\alpha}\cdot\bm{s}(p)
        -\bm{\alpha}\cdot\bm{k}\Big)\,d\bm{\alpha}.
\end{equation}
Let
\[
    \mathcal B:=\prod_{i=1}^r
        \Big[-\frac{1}{2d_i},\frac{1}{2d_i}\Big].
\]
Following~\cite[Section~8]{MS26} and using the fact that
$s_{q_i}(p)\equiv p\bmod d_i$, we can rewrite~\eqref{circle_method} as
\[
    S(x)=d_1\cdots d_r\int_{\mathcal B}
    \sum_{\substack{p\le x\\
        p\equiv k_i\bmod d_i \\ (1\le i\le r)}}
    e\Big(\bm{\alpha}\cdot\bm{s}(p)
        -\bm{\alpha}\cdot\bm{k}\Big)\,d\bm{\alpha}.
\]
We now split the integral into the contributions from the major and minor arcs:
\[
    S(x)=S_{\mathcal M}(x)+S_{\mathbbm m}(x),
\]
where
\[
    \mathcal M:=\Big[-\frac{K}{\sqrt{\log x}},
        \frac{K}{\sqrt{\log x}}\Big]^r,
    \qquad
    \mathbbm m:=\mathcal B\setminus\mathcal M,
\]
and $K:=B_0\sqrt{\log\log x}$ for a sufficiently large fixed constant $B_0>0$ to be chosen later.

Next, put $L_i:=\lfloor\log_{q_i}x\rfloor+1$ for $i=1,\ldots,r$.
Let $\eps_{j,i}(n)$ denote the $j$-th digit of $n$ in base $q_i$, so that
\[
    s_{q_i}(n)=\sum_{0\le j<L_i}\eps_{j,i}(n).
\]


\subsection{Contribution of the minor arcs}

We estimate the integral over the minor arcs using the following bound from our previous work~\cite[Proposition~8.1]{MS26}.

\begin{proposition}\label{minor_arcs_prop}
    Let $q_i,k_i,Q_0$ be as above, and let $a_0\bmod Q_0$ be the unique solution to the system of congruences $a_0\equiv k_i\bmod d_i$ for $1\le i\le r$. Then there exist constants $c,\kappa>0$ such that, for all sufficiently large $x$ and all $\bm{\alpha}\in[0,1]^r$, one has
    \[
        \sum_{\substack{p\le x\\
            p\equiv k_i\bmod d_i \\ (1\le i\le r)}}
        e\big(\bm{\alpha}\cdot\bm{s}(p)\big)
        \ll
        \pi(x;a_0,Q_0)\cdot
        x^{-c\sum_{i=1}^r\norm{d_i\alpha_i}^2}
        +x^{1-\kappa}.
    \]
\end{proposition}

The minor arcs are given by the union
\[
    \mathbbm m
    =\bigcup_{i=1}^r
    \Big\{\bm{\alpha}\in\mathcal B:
        |\alpha_i|>\frac{K}{\sqrt{\log x}}\Big\}.
\]
Following~\cite{MS26}, we bound the total contribution from the minor arcs by the sum of the integrals of the absolute value over these $r$ strips. Since $\norm{d_i\alpha_i}=d_i|\alpha_i|$ on $\mathcal B$, applying Proposition~\ref{minor_arcs_prop}, making the substitution $u_i=\alpha_i\sqrt{\log x}$ for $1\le i\le r$ and estimating the Gaussian tails, we obtain, for some sufficiently small $c_0=c_0(c,q_1,\ldots,q_r)>0$,
\begin{multline}\label{minor_arc_contrib}
    |S_{\mathbbm m}(x)|
    \ll
    \frac{\pi(x;a_0,Q_0)}{(\log x)^{r/2}}
    \bigg(\int_K^\infty \exp(-c_0u^2)\,du\bigg)
    \bigg(\int_{\R}\exp(-c_0v^2)\,dv\bigg)^{r-1}
    +x^{1-\kappa}
    \\ \ll
    \frac{\pi(x;a_0,Q_0)}{(\log x)^{r/2}}
    \frac{\exp(-c_0K^2)}{K}
    +x^{1-\kappa}.
\end{multline}
Since $K=B_0\sqrt{\log\log x}$, we have
$\exp(-c_0K^2)=(\log x)^{-c_0B_0^2}$.
Thus, choosing $B_0$ sufficiently large in terms of $c_0$, we obtain
\[
    |S_{\mathbbm m}(x)|
    \ll
    \frac{\pi(x)}{(\log x)^{(r+1)/2}}.
\]

It remains to evaluate the contribution from the major arcs.


\subsection{Reduction to moments}

We first remove the lowest and highest digits. Put $T:=(\log\log x)^6$ and define
\[
    \mathcal J_i:=
    \Big\{j\in\mathbb Z:e^T\le q_i^{j+1}\le xe^{-T}\Big\},
    \qquad
    s_{q_i}^{\ast}(n):=
    \sum_{j\in\mathcal J_i}\eps_{j,i}(n).
\]
Next, let $\widetilde L_i:=\#\mathcal J_i$. Since
$|s_{q_i}(n)-s_{q_i}^{\ast}(n)|\ll (\log\log x)^6$
for $n\le x$ and $|\alpha_i|\le\frac{K}{\sqrt{\log x}}$
on the major arcs, we have
\[
    e\big(\bm{\alpha}\cdot\bm{s}(p)\big)
    =
    e\big(\bm{\alpha}\cdot\bm{s}^{\ast}(p)\big)
    +
    O\Big(
        \frac{(\log\log x)^{13/2}}{\sqrt{\log x}}
    \Big).
\]
Estimating the contribution of the error term trivially after
summing over $p\le x$ and integrating over $\mathcal M$, we obtain
\begin{equation}\label{truncate_boundary_digits}
    S_{\mathcal M}(x)
    =
    d_1\cdots d_r
    \int_{\mathcal M}
    \sum_{\substack{p\le x\\p\equiv a_0\bmod Q_0}}
    e\big(
        \bm{\alpha}\cdot\bm{s}^{\ast}(p)
        -\bm{\alpha}\cdot\bm{k}
    \big)\,d\bm{\alpha}
    +
    O\bigg(
        \pi(x)\frac{(\log\log x)^{(r+13)/2}}
                         {(\log x)^{(r+1)/2}}
    \bigg).
\end{equation}

Our next goal is to prove the following lemma, which is the
analogue of~\cite[Lemma~8.2]{MS26}.

\begin{lemma}\label{central_digits_major_arc}
    Let $K$ and $x$ be as above. Uniformly for
    $|\alpha_i|\le\frac{K}{\sqrt{\log x}}$, $1\le i\le r$,
    one has
    \[
        \frac{1}{\pi(x;a_0,Q_0)}
        \sum_{\substack{p\le x\\p\equiv a_0\bmod Q_0}}
        e\big(\bm{\alpha}\cdot\bm{s}^{\ast}(p)\big)
        =
        \prod_{i=1}^r
        \bigg(
            \frac{1}{q_i}
            \sum_{a=0}^{q_i-1}e(\alpha_i a)
        \bigg)^{\widetilde L_i}
        +O\bigg(
            \frac{(\log\log x)^{27/2}}{\sqrt{\log x}}
        \bigg).
    \]
\end{lemma}

Theorem~\ref{thm_primes} can then be deduced from
Lemma~\ref{central_digits_major_arc} in basically the same way
as~\cite[Theorem~1.5]{MS26} was deduced from~\cite[Lemma~8.2]{MS26}.
Indeed, put $Y_i:=\log_{q_i}x$. The contribution of the error
term in Lemma~\ref{central_digits_major_arc} to
$S_{\mathcal M}(x)$ is
\begin{equation}\label{absorbing}
    \ll \operatorname{vol}(\mathcal M)\cdot\pi(x;a_0,Q_0)
    \cdot\frac{(\log\log x)^{27/2}}{\sqrt{\log x}}
    \ll \pi(x)\frac{(\log\log x)^{(r+27)/2}}
                       {(\log x)^{(r+1)/2}}.
\end{equation}
This also absorbs the error term in~\eqref{truncate_boundary_digits}.

Next, for $\Phi_q(t):=q^{-1}\sum_{a=0}^{q-1}e(ta)$,
a Taylor expansion gives
\[
    \Phi_q(t)=e(\mu_qt)
    \exp\big(-2\pi^2\sigma_q^2t^2+O_q(|t|^3)\big)
    \qquad\text{as }t\to0.
\]
Since $\widetilde L_i=Y_i+O((\log\log x)^6)$, we obtain,
uniformly for $|t|\le\frac{K}{\sqrt{\log x}}$,
\[
    \Phi_{q_i}(t)^{\widetilde L_i}
    =e(\mu_{q_i}tY_i)
    \exp(-2\pi^2\sigma_{q_i}^2t^2Y_i)
    +O\Big(
        (\log x)|t|^3
        +(\log\log x)^6|t|
        +(\log\log x)^6|t|^2
    \Big).
\]
The whole error term is bounded by
$O(\frac{(\log\log x)^{13/2}}{\sqrt{\log x}})$, so its
contribution to $S_{\mathcal M}(x)$ is also absorbed
by~\eqref{absorbing}.
Since the integrand factors into a product of functions of the
individual variables $\alpha_i$, we obtain
\begin{multline*}
    S_{\mathcal M}(x)
    =d_1\cdots d_r\cdot\pi(x;a_0,Q_0)
    \cdot
    \prod_{i=1}^r
    \bigg(
        \int_{-K/\sqrt{\log x}}^{K/\sqrt{\log x}}
        e\big(\alpha_i(\mu_{q_i}Y_i-k_i)\big)
        \exp\big(-2\pi^2\sigma_{q_i}^2Y_i\alpha_i^2\big)
        \,d\alpha_i
    \bigg)
    \\
    +O\bigg(
        \pi(x)\frac{(\log\log x)^{(r+27)/2}}
                         {(\log x)^{(r+1)/2}}
    \bigg).
\end{multline*}
Extending these integrals to the whole real line costs
$O(\frac{\pi(x)}{(\log x)^{r/2}}\exp(-cK^2))$ for some $c>0$.
Choosing $B_0$ in the definition of $K$ sufficiently large in
terms of $c$, we see that this error is absorbed by~\eqref{absorbing}.
The same applies to the contribution from the minor arcs
in~\eqref{minor_arc_contrib}. Finally, since
\[
    \int_{\R}
        e\big(t(\mu_{q_i}Y_i-k_i)\big)
        \exp(-2\pi^2\sigma_{q_i}^2Y_i t^2)\,dt
    =
    \frac{\exp \big(-\frac{(k_i-\mu_{q_i}Y_i)^2}
                           {2\sigma_{q_i}^2Y_i}\big)}
         {\sqrt{2\pi\sigma_{q_i}^2Y_i}},
\]
the desired result follows from the Siegel--Walfisz theorem,
which gives
\[
    \pi(x;a_0,Q_0)
    =\frac{\pi(x)}{\varphi(Q_0)}
    +O\Big(\frac{x}{(\log x)^{10r}}\Big).
\] In light of recent developments, we mention that the GRH for Dirichlet $L$-functions implies the much
sharper error term. For our purposes, however, the classical estimate above suffices.
It therefore remains to prove
Lemma~\ref{central_digits_major_arc}.


\subsection{Proof of Lemma~\ref{central_digits_major_arc}}
Let
\[
    \lambda := \max_{1\le i\le r}|\alpha_i|
    \le \frac{K}{\sqrt{\log x}}.
\]
We first note that all the retained digit positions satisfy
\[
    e^T \le q_i^{j+1} \le x e^{-T}
    \qquad (1\le i\le r,\ j\in\mathcal J_i).
\]
Our goal is to compare the following two expressions:
\begin{equation} \label{two_expressions_compare}
    \frac1{\pi(x;a_0,Q_0)}
    \sum_{\substack{p\le x\\p\equiv a_0\bmod Q_0}}
    e\bigg(\sum_{i=1}^r\alpha_i s_{q_i}^{\ast}(p)\bigg)
    \qquad\text{and}\qquad
    \prod_{i=1}^r
    \bigg(\frac1{q_i}\sum_{a=0}^{q_i-1}e(\alpha_i a)\bigg)^{\widetilde L_i}.
\end{equation}
Put
\[
    \mu_i:=\mu_{q_i}=\frac{q_i-1}{2},\qquad
    T_i(p):=\sum_{j\in\mathcal J_i}
             \big(\eps_{j,i}(p)-\mu_i\big),
    \qquad
    \phi_i:=\frac1{q_i}\sum_{a=0}^{q_i-1}
             e\big(\alpha_i(a-\mu_i)\big).
\]
Since
\[
    s_{q_i}^{\ast}(p)=\mu_i\widetilde L_i+T_i(p),
    \qquad
    \frac1{q_i}\sum_{a=0}^{q_i-1}e(\alpha_i a)
    =e(\alpha_i\mu_i)\phi_i,
\]
both expressions in~\eqref{two_expressions_compare} contain the same
factor $e(\sum_i\alpha_i\mu_i\widetilde L_i)$, which has modulus one.
It therefore suffices to compare the normalized sum over primes
involving the centered sums of digits $T_i(p)$ with
$\prod_{i=1}^r\phi_i^{\widetilde L_i}$.
The latter expression corresponds to the model of independent
uniform digits. Indeed, if the $X_{j,i}$ are independent random
variables uniformly distributed on $\{0,\ldots,q_i-1\}$ and
$Z_i=\sum_{j\in\mathcal J_i}(X_{j,i}-\mu_i)$, then
\[
    \mathbb E e\bigg(\sum_{i=1}^r\alpha_i Z_i\bigg)
    =
    \prod_{i=1}^r\prod_{j\in\mathcal J_i}
    \mathbb E e\big(\alpha_i(X_{j,i}-\mu_i)\big)
    =\prod_{i=1}^r\phi_i^{\widetilde L_i}.
\]

Next, denote the set of all retained digit positions by
\[
    \mathcal D := \big\{(j,i):1\le i\le r,\ j\in\mathcal J_i\big\},
    \qquad
    M := \#\mathcal D = \sum_{i=1}^r\widetilde L_i \ll \log x.
\]
List these positions in decreasing order of their corresponding
denominators:
\[
    (j_1,i_1),\ldots,(j_M,i_M),
    \qquad
    D_1>D_2>\cdots>D_M,\qquad D_m:=q_{i_m}^{j_m+1}.
\]
Note that the denominators corresponding to distinct positions
are distinct, since the bases are pairwise coprime.
For $1\le m\le M$, put
\[
    y_m(p):=\alpha_{i_m}
          \big(\eps_{j_m,i_m}(p)-\mu_{i_m}\big),
    \qquad
    \Phi_m:=
    \frac1{\pi(x;a_0,Q_0)}
    \sum_{\substack{p\le x\\p\equiv a_0\bmod Q_0}}
    e\bigg(\sum_{v=1}^m y_v(p)\bigg),
\]
and let $\Phi_0:=1$. Clearly,
\[
    \Phi_M=
    \frac1{\pi(x;a_0,Q_0)}
    \sum_{\substack{p\le x\\p\equiv a_0\bmod Q_0}}
    e\bigg(\sum_{i=1}^r\alpha_iT_i(p)\bigg).
\]
We can now compare the two expressions
in~\eqref{two_expressions_compare} in $M$ steps.
At each step $m$, we compare $\Phi_m$ with
$\phi_{i_m}\Phi_{m-1}$: the former adds the actual digit
$\eps_{j_m,i_m}(p)$, while the latter introduces the
factor corresponding to an independent digit in the same base.
Write
\[
    E_m:=\Phi_m-\phi_{i_m}\Phi_{m-1}.
\]
Multiplying by the remaining independent factors gives
\[
    E_m\prod_{v=m+1}^M\phi_{i_v}
    =
    \Phi_m\prod_{v=m+1}^M\phi_{i_v}
    -
    \Phi_{m-1}\prod_{v=m}^M\phi_{i_v}.
\]
Summing over $m$ and using $\Phi_0=1$, we obtain by telescoping
\begin{equation} \label{central_telescope}
    \Phi_M-\prod_{i=1}^r\phi_i^{\widetilde L_i}
    =
    \sum_{m=1}^M E_m\prod_{v=m+1}^M\phi_{i_v}.
\end{equation}
Since $|\phi_i|\le1$ and $M\ll\log x$, it therefore suffices
to show that, uniformly for $1\le m\le M$,
\[
    |E_m|\ll
    \frac{(\log\log x)^{27/2}}{(\log x)^{3/2}}.
\]

Fix $1\le m\le M$. The corresponding digit position is
$(j_m,i_m)$, and its denominator is $D_m=q_{i_m}^{j_m+1}$.
Split the preceding $m-1$ summands
into two sums as follows:
\begin{align*}
    S_{m,\mathrm{far}}(p)
    &:=
    \sum_{\substack{v<m\\D_v>e^TD_m}}
    \alpha_{i_v}\big(\eps_{j_v,i_v}(p)-\mu_{i_v}\big),\\
    S_{m,\mathrm{near}}(p)
    &:=
    \sum_{\substack{v<m\\D_m<D_v\le e^TD_m}}
    \alpha_{i_v}\big(\eps_{j_v,i_v}(p)-\mu_{i_v}\big).
\end{align*}
In particular,
\begin{align*}
    \sum_{v=1}^{m-1}y_v(p)
    &=S_{m,\mathrm{far}}(p)+S_{m,\mathrm{near}}(p),\\
    \sum_{v=1}^{m}y_v(p)
    &=S_{m,\mathrm{far}}(p)+S_{m,\mathrm{near}}(p)+y_m(p).
\end{align*}
For the remainder of this step, write $S_{\rm far}=S_{m,\mathrm{far}}$
and $S_{\rm near}=S_{m,\mathrm{near}}$. Both sums are empty when
$m=1$, and both are redefined at each step $m$.

In base $q_s$, a ``near'' position $(k,s)$ must satisfy
\[
    \log D_m<(k+1)\log q_s\le\log D_m+T.
\]
It follows that
\[
    \#\big\{v<m:D_v\le e^TD_m\big\}
    \le\sum_{s=1}^r
    \bigg(1+\Big\lfloor\frac{T}{\log q_s}\Big\rfloor\bigg)
    \ll T,
    \qquad\text{and hence}\qquad
    |S_{\rm near}(p)|\ll\lambda T.
\]
All other preceding positions are ``far'', and there may be as many
as $O(\log x)$ of them.

Put $g_i(d):=e(\alpha_i(d-\mu_i))-\phi_i$. Then
$\sum_{d=0}^{q_i-1}g_i(d)=0$. Moreover,
\begin{align*}
    g_i(d)
    &=\frac1{q_i}\sum_{a=0}^{q_i-1}
        e\big(\alpha_i(a-\mu_i)\big)
        \big(e(\alpha_i(d-a))-1\big),\\
    |g_i(d)|
    &\le \frac{2\pi|\alpha_i|}{q_i}\sum_{a=0}^{q_i-1}|d-a|
    \le 2\pi(q_i-1)|\alpha_i|.
\end{align*}
Subtracting the two sums over primes in the definition of $E_m$,
we obtain
\begin{align}
    E_m
    &=\frac1{\pi(x;a_0,Q_0)}
    \sum_{\substack{p\le x\\p\equiv a_0\bmod Q_0}}
    e\big(S_{\rm far}(p)+S_{\rm near}(p)\big)
    \big(e(y_m(p))-\phi_{i_m}\big) \notag\\
    &=\frac1{\pi(x;a_0,Q_0)}
    \sum_{\substack{p\le x\\p\equiv a_0\bmod Q_0}}
    e\big(S_{\rm far}(p)\big)e\big(S_{\rm near}(p)\big)
    g_{i_m}\big(\eps_{j_m,i_m}(p)\big).
    \label{central_step_error}
\end{align}

We claim that the following two bounds hold uniformly in $m$
and, in the second bound, in the choice of the ``near'' position
$v<m$:
\begin{align}
    &\frac1{\pi(x;a_0,Q_0)}
    \bigg|\sum_{\substack{p\le x\\p\equiv a_0\bmod Q_0}}
    e\big(S_{\rm far}(p)\big)
    g_{i_m}\big(\eps_{j_m,i_m}(p)\big)\bigg|
    \ll (\log x)^{-4},\notag\\
    &\frac1{\pi(x;a_0,Q_0)}
    \bigg|\sum_{\substack{p\le x\\p\equiv a_0\bmod Q_0}}
    e\big(S_{\rm far}(p)\big)
    g_{i_m}\big(\eps_{j_m,i_m}(p)\big)
    \big(\eps_{j_v,i_v}(p)-\mu_{i_v}\big)\bigg|
    \ll (\log x)^{-4}.
    \label{central_one_two}
\end{align}
To see why these two bounds suffice, we insert the Taylor expansion
\[
    e\big(S_{\rm near}(p)\big)
    =1+2\pi i
    \sum_{\substack{v<m\\D_v\le e^TD_m}}
    \alpha_{i_v}\big(\eps_{j_v,i_v}(p)-\mu_{i_v}\big)
    +O\big(|S_{\rm near}(p)|^2\big)
\]
into~\eqref{central_step_error}. The constant term gives the first
sum in~\eqref{central_one_two}, while each summand of the linear
term gives the second sum in~\eqref{central_one_two} for the
corresponding $v$, multiplied by $2\pi i\alpha_{i_v}$.

Consequently, assuming~\eqref{central_one_two} and using the
bounds $|S_{\rm near}(p)|\ll\lambda T$ and $|g_i(d)|\ll\lambda$,
we obtain
\begin{multline*}
    |E_m| \ll \frac{1}{(\log x)^4}
    +\sum_{\substack{v<m\\D_v\le e^TD_m}}
    \frac{|\alpha_{i_v}|}{(\log x)^4}
    +\frac1{\pi(x;a_0,Q_0)}
    \sum_{\substack{p\le x\\p\equiv a_0\bmod Q_0}}
    |S_{\rm near}(p)|^2
    \big|g_{i_m}(\eps_{j_m,i_m}(p))\big| \\
    \ll \frac{1}{(\log x)^4}
    +\frac{\lambda T}{(\log x)^4}
    +(\lambda T)^2\lambda
    \ll \frac{1}{(\log x)^4}+\lambda^3T^2
    \ll \frac{(\log\log x)^{27/2}}{(\log x)^{3/2}},
\end{multline*}
where we used
$\lambda\le B_0\sqrt{\frac{\log\log x}{\log x}}$ and
$T=(\log\log x)^6$.
Thus, by~\eqref{central_telescope}, together with $|\phi_i|\le1$
and $M\ll\log x$, we have
\[
    \bigg|\Phi_M-\prod_{i=1}^r\phi_i^{\widetilde L_i}\bigg|
    \le\sum_{m=1}^M|E_m|
    \ll\frac{(\log\log x)^{27/2}}{\sqrt{\log x}}.
\]
It therefore remains to prove~\eqref{central_one_two}.

To prove~\eqref{central_one_two}, take
$R=\lceil A\log\log x\rceil$, where $A$ is a sufficiently large
constant depending on $\bm q$ and $B_0$. We first replace
$e(S_{\rm far}(p))$ by its Taylor polynomial of degree $2R-1$.
To estimate the error in this approximation, we only need an
elementary counting argument.

For fixed $m$ and $i$, put 
\[
    U_i(n):=\sum_{\substack{v<m\\i_v=i\\D_v>e^TD_m}}
             \big(\eps_{j_v,i}(n)-\mu_i\big),\qquad
    s_i:=\#\big\{v<m:i_v=i,\ D_v>e^TD_m\big\}.
\]
Thus $S_{\rm far}(p)=\sum_{i=1}^r\alpha_i U_i(p)$. Put
$J=1+\lfloor\log_{q_i}x\rfloor$. On the complete block
$0\le n<q_i^J$, every string of $J$ digits occurs exactly once. Moreover, every odd moment of a centered digit vanishes, since
\[
    \sum_{a=0}^{q_i-1}(a-\mu_i)^{2k+1}=0
    \qquad(k\ge0).
\]
Thus, a term in the expansion of $U_i(n)^{2R}$ has zero average over $0\le n<q_i^J$ unless each digit position occurs an even number of times. In this case, the $2R$ factors can be paired so that the two factors in each pair correspond to the same digit position. There are at most $\frac{(2R)!}{2^R R!}$ such pairings of the $2R$ factors and at most $s_i^R$ choices of digit positions for the pairs. Since $|\eps_{j,i}(n)-\mu_i|\le\mu_i$, we obtain
\[
    \frac1{q_i^J}\sum_{0\le n<q_i^J}|U_i(n)|^{2R}
    \le \frac{(2R)!}{2^R R!} s_i^R\mu_i^{2R}.
\]

By positivity, we can bound the sum over primes $p\le x$ by
the sum over all integers $0\le n<q_i^J$. Since $s_i \ll\log x$
and $\frac{1}{\pi(x;a_0,Q_0)} q_i^J \ll \log x$, we obtain
\begin{align*}
    \frac1{\pi(x;a_0,Q_0)}
    \sum_{\substack{p\le x\\p\equiv a_0\bmod Q_0}}
    |U_i(p)|^{2R}
    &\le
    \frac1{\pi(x;a_0,Q_0)}
    \sum_{0\le n<q_i^J}|U_i(n)|^{2R}\\
    &\le
    \frac{q_i^J}{\pi(x;a_0,Q_0)}
    \frac{(2R)!}{2^R R!} s_i^R \mu_i^{2R}
    \ll \log x\frac{(2R)!}{R!}
    (C_{\bm q}\log x)^R
\end{align*}
for some constant $C_{\bm q}>0$.
Since $S_{\rm far}(p)=\sum_{i=1}^r\alpha_i U_i(p)$ and
\[
    \bigg|\sum_{i=1}^r z_i\bigg|^{2R}
    \le r^{2R-1}\sum_{i=1}^r|z_i|^{2R},
\]
we deduce that
\begin{multline*}
    \frac1{\pi(x;a_0,Q_0)}
    \sum_{\substack{p\le x\\p\equiv a_0\bmod Q_0}}
    |2\pi S_{\rm far}(p)|^{2R}\\
    \le
    (2\pi)^{2R}r^{2R-1}\lambda^{2R}
    \sum_{i=1}^r
    \frac1{\pi(x;a_0,Q_0)}
    \sum_{\substack{p\le x\\p\equiv a_0\bmod Q_0}}
    |U_i(p)|^{2R}
    \ll
    \log x\frac{(2R)!}{R!}
    (C_{\bm q}\lambda^2\log x)^R,
\end{multline*}
where we have increased $C_{\bm q}$ to absorb the factors
$(2\pi)^{2R}r^{2R}$.

Consequently, by Taylor's formula with integral remainder,
the above bound and Stirling's formula, we obtain
\begin{align*}
    &\frac1{\pi(x;a_0,Q_0)}
    \sum_{\substack{p\le x\\p\equiv a_0\bmod Q_0}}
    \bigg|e\big(S_{\rm far}(p)\big)-
    \sum_{u=0}^{2R-1}\frac{(2\pi i S_{\rm far}(p))^u}{u!}\bigg|\\
    &\qquad\le
    \frac1{(2R)!\,\pi(x;a_0,Q_0)}
    \sum_{\substack{p\le x\\p\equiv a_0\bmod Q_0}}
    |2\pi S_{\rm far}(p)|^{2R}\\
    &\qquad\ll
    \log x\frac{(C_{\bm q}\lambda^2\log x)^R}{R!}
    \le \log x
    \bigg(\frac{eC_{\bm q}B_0^2\log\log x}{R}\bigg)^R
    \ll \frac1{(\log x)^6},
\end{align*}
provided that $A$ is sufficiently large.
Since the remaining factors in~\eqref{central_one_two} are
bounded, this replacement costs $O((\log x)^{-6})$ in each
of the two sums.

Next, we expand each power $S_{\rm far}(p)^u$ in the Taylor
polynomial. For each $0\le u\le 2R-1$ and each ordered choice
of ``far'' positions $w_1,\ldots,w_u$, the corresponding term
in the expansion of the second sum in~\eqref{central_one_two}
is
\begin{multline*}
    \frac{(2\pi i)^u}{u!}\prod_{b=1}^u\alpha_{i_{w_b}}
    \cdot
    \frac1{\pi(x;a_0,Q_0)}
    \sum_{\substack{p\le x\\p\equiv a_0\bmod Q_0}}
    g_{i_m}\big(\eps_{j_m,i_m}(p)\big)
    \big(\eps_{j_v,i_v}(p)-\mu_{i_v}\big)
    \prod_{b=1}^u
    \big(\eps_{j_{w_b},i_{w_b}}(p)-\mu_{i_{w_b}}\big).
\end{multline*}
Here the positions $w_b$ may repeat, but $D_{w_b}>e^TD_m$
for every $b$. In particular, none of them coincides with
$m$ or $v$. For the corresponding estimate for the first sum in~\eqref{central_one_two}, we simply omit the factor
$\eps_{j_v,i_v}(p)-\mu_{i_v}$.

We first estimate the sum of the absolute values of the
coefficients in front of the normalized sums over primes.
Since $|\alpha_i|\le\lambda$ and there are at most $M^u$
ordered choices of the ``far'' positions $w_1,\ldots,w_u$
(with repetitions allowed), we have
\begin{align} \label{to_recall}
    \sum_{u=0}^{2R-1}
    \sum_{\substack{w_1,\ldots,w_u<m\\
                    D_{w_b}>e^TD_m\\ (1\le b\le u)}}
    \frac{(2\pi)^u}{u!}
    \prod_{b=1}^u|\alpha_{i_{w_b}}|
    &\le
    \sum_{u=0}^{2R-1}\frac{(2\pi M\lambda)^u}{u!}
    \notag\\
    &\le (1+2\pi M\lambda)^{2R}
    \le \exp\big(O((\log\log x)^2)\big),
\end{align}
where for the second inequality we used the binomial theorem
and for the last one we used $R\ll\log\log x$ and
$\log(1+2\pi M\lambda)\ll\log\log x$, since $M\ll\log x$
and $\lambda\le1$.

We now estimate the inner sums over primes.
For each position $t$, define the function $f_t$ on
$\{0,\ldots,q_{i_t}-1\}$ by
\[
    f_t(a):=
    \begin{cases}
        g_{i_m}(a),&t=m,\\
        a-\mu_{i_t},&t\ne m.
    \end{cases}
\]
Thus, after the Taylor expansion, the product occurring in the
second sum in~\eqref{central_one_two} can be written as
\begin{align}
    &g_{i_m}\big(\eps_{j_m,i_m}(p)\big)
    \big(\eps_{j_v,i_v}(p)-\mu_{i_v}\big)
    \prod_{b=1}^u
    \big(\eps_{j_{w_b},i_{w_b}}(p)-\mu_{i_{w_b}}\big)
    \notag\\
    &\qquad=
    f_m\big(\eps_{j_m,i_m}(p)\big)
    f_v\big(\eps_{j_v,i_v}(p)\big)
    \prod_{b=1}^u
    f_{w_b}\big(\eps_{j_{w_b},i_{w_b}}(p)\big).
    \label{above_product}
\end{align}
Next, for each position $t$, put
\[
    F_t(z):=\sum_{a=0}^{q_{i_t}-1}
    f_t(a)\mathbf 1_{[a/q_{i_t},(a+1)/q_{i_t})}(\{z\}).
\]
Since $D_t=q_{i_t}^{j_t+1}$, we have
\[
    \eps_{j_t,i_t}(p)=a
    \quad\Longleftrightarrow\quad
    \bigg\{\frac{p}{D_t}\bigg\}
    \in\Big[\frac{a}{q_{i_t}},\frac{a+1}{q_{i_t}}\Big),
\]
and therefore
\[
    f_t\big(\eps_{j_t,i_t}(p)\big)
    =F_t\Big(\frac{p}{D_t}\Big).
\]
Consequently, the product in~\eqref{above_product} is equal to
\begin{equation}\label{product_digit_functions}
    F_m\Big(\frac{p}{D_m}\Big)
    F_v\Big(\frac{p}{D_v}\Big)
    \prod_{b=1}^u F_{w_b}\Big(\frac{p}{D_{w_b}}\Big).
\end{equation}

We now approximate each of the functions $F_t$ by a
trigonometric polynomial, following the approach
in~\cite[pp.~24--25]{Drmota_01} and~\cite[Section~8]{MS26}.
Put $H:=\lceil\exp((\log\log x)^3)\rceil$ and $w:=H^{-1/2}$.
First, we smooth $F_t$ by taking
\[
    F_t^{(w)}(z):=\frac1w\int_{-w/2}^{w/2}F_t(z+y)\,dy,
\]
and then consider its Fourier series truncated at $|h|\le H$:
\[
    P_t(z):=\sum_{|h|\le H}c_t(h)e(hz),
    \qquad
    c_t(h):=\int_0^1 F_t^{(w)}(z)e(-hz)\,dz.
\]
Since $F_t$ is $1$-periodic and both choices of $f_t$ have
mean zero, we obtain
\begin{multline*}
    c_t(0)
    =\int_0^1 F_t^{(w)}(z)\,dz
    =\frac1w\int_{-w/2}^{w/2}
        \bigg(\int_0^1 F_t(z+y)\,dz\bigg)\,dy
    =\frac1w\int_{-w/2}^{w/2}
        \bigg(\int_0^1 F_t(z)\,dz\bigg)\,dy\\
    =\int_0^1 F_t(z)\,dz
    =\sum_{a=0}^{q_{i_t}-1}
        f_t(a)\int_{a/q_{i_t}}^{(a+1)/q_{i_t}}dz
    =\frac1{q_{i_t}}\sum_{a=0}^{q_{i_t}-1}f_t(a)=0.
\end{multline*}

For $h\ne0$, integrating over each digit interval gives
\[
    \int_{a/q_{i_t}}^{(a+1)/q_{i_t}}e(-hz)\,dz
    =
    e\Big(-\frac{ha}{q_{i_t}}\Big)
    \frac{1-e(-h/q_{i_t})}{2\pi i h}.
\]
Consequently, by a similar computation, we obtain
\[
    c_t(h)
    =\frac1w\int_{-w/2}^{w/2}e(hy)\,dy
    \int_0^1 F_t(z)e(-hz)\,dz
    =
    \frac{\sin(\pi hw)}{\pi hw}
    \frac{1-e(-h/q_{i_t})}{2\pi i h}
    \sum_{a=0}^{q_{i_t}-1}
    f_t(a)e\Big(-\frac{ha}{q_{i_t}}\Big).
\]
Hence,
\[
    c_t(h)=0\quad\text{if }q_{i_t}\mid h,
    \qquad\text{and}\qquad
    |c_t(h)|\ll\min\Big\{\frac1{|h|},\frac1{w|h|^2}\Big\},
    \quad h\ne0.
\]

Replacing each of the $u+2$ factors $F_t$ in
\eqref{product_digit_functions} by the corresponding
trigonometric polynomial $P_t$, we obtain
\begin{equation} \label{initial_product}
    F_m\Big(\frac{p}{D_m}\Big)
    F_v\Big(\frac{p}{D_v}\Big)
    \prod_{b=1}^u F_{w_b}\Big(\frac{p}{D_{w_b}}\Big)
    =
    P_m\Big(\frac{p}{D_m}\Big)
    P_v\Big(\frac{p}{D_v}\Big)
    \prod_{b=1}^u P_{w_b}\Big(\frac{p}{D_{w_b}}\Big)
    +\mathcal E(p),
\end{equation}
where $\mathcal E(p)$ denotes the resulting error.
We will estimate the average of $|\mathcal E(p)|$ over primes below.
By the definition of $P_t$, the product on the right-hand side
of~\eqref{initial_product} is equal to
\[
    \bigg(\sum_{|h|\le H}c_m(h)
        e\Big(\frac{hp}{D_m}\Big)\bigg)
    \bigg(\sum_{|h'|\le H}c_v(h')
        e\Big(\frac{h'p}{D_v}\Big)\bigg)
    \cdot
    \prod_{b=1}^u
    \bigg(\sum_{|h_b|\le H}c_{w_b}(h_b)
        e\Big(\frac{h_bp}{D_{w_b}}\Big)\bigg).
\]
Multiplying out these sums, we finally obtain
\begin{multline*}
    g_{i_m}\big(\eps_{j_m,i_m}(p)\big)
    \big(\eps_{j_v,i_v}(p)-\mu_{i_v}\big)
    \prod_{b=1}^u
    \big(\eps_{j_{w_b},i_{w_b}}(p)-\mu_{i_{w_b}}\big)
    \\
    =
    \sum_{\substack{|h|,|h'|\le H\\
                    |h_1|,\ldots,|h_u|\le H}}
    c_m(h)c_v(h')\prod_{b=1}^u c_{w_b}(h_b)\,
    e\bigg(
        p\Big(\frac{h}{D_m}+\frac{h'}{D_v}
        +\sum_{b=1}^u\frac{h_b}{D_{w_b}}\Big)
    \bigg)
    +\mathcal E(p).
\end{multline*}
In particular, since $c_m(0)=c_v(0)=0$, every nonzero term in
the above sum has $h\ne0$ and $h'\ne0$. Moreover,
$q_{i_m}\nmid h$ and $q_{i_v}\nmid h'$.
For the first sum in~\eqref{central_one_two}, we obtain the
same expression with the factor corresponding to position $v$
and the associated frequency $h'$ omitted.

We next estimate the contribution of $\mathcal E(p)$. First,
consider a single digit factor. To simplify the notation, write
$q=q_{i_t}$, $D=D_t$, $F=F_t$, $F^{(w)}=F_t^{(w)}$,
$P=P_t$ and $c(h)=c_t(h)$. We have
\[
    F(z)-P(z)
    =\big(F(z)-F^{(w)}(z)\big)+\big(F^{(w)}(z)-P(z)\big).
\]
We bound the two differences separately.

For the first difference, recall that $F^{(w)}(z)$ is the
average of $F$ over $[z-\frac{w}{2},z+\frac{w}{2}]$.
If this interval contains no digit endpoint $\frac{a}{q}$
modulo one, then $F$ is constant on the interval, and hence
$F^{(w)}(z)=F(z)$. Since $F$ is bounded, it follows that
\[
    \Big|F\Big(\frac{p}{D}\Big)-F^{(w)}\Big(\frac{p}{D}\Big)\Big|
    \ll \sum_{a=0}^{q-1}
    \mathbf 1_{\{\|p/D-a/q\|\le w/2\}}.
\]

Fix an endpoint $\frac{a}{q}$ and bound the sum over primes
by the sum over all integers $1\le n\le x$ satisfying the same
condition. In each block of $D$ consecutive integers, the points
$\{\frac{n}{D}\}$ are spaced $\frac{1}{D}$ apart, so at most
$wD+2$ of them lie in an interval of length $w$ modulo one.
There are at most $\frac{x}{D}+1$ such blocks, including the
last incomplete one. Summing over the $q$ endpoints, we obtain
\begin{align*}
    \frac1{\pi(x;a_0,Q_0)}
    \sum_{\substack{p\le x\\p\equiv a_0\bmod Q_0}}
    \Big|F\Big(\frac{p}{D}\Big)-F^{(w)}\Big(\frac{p}{D}\Big)\Big|
    &\ll
    \frac{(x/D+1)(wD+2)}{\pi(x;a_0,Q_0)}\\
    &\ll (\log x)(w+D^{-1})
    \ll (\log x)(w+e^{-T}).
\end{align*}
Here we used $D\le x$, so that $\frac{x}{D}+1\le\frac{2x}{D}$,
together with $\pi(x;a_0,Q_0)\gg\frac{x}{\log x}$
and $D\ge e^T$.

For the second difference, the bound for the Fourier coefficients
gives, uniformly in $z$,
\[
    |F^{(w)}(z)-P(z)|
    \le \sum_{|h|>H}|c(h)|
    \ll \frac1w\sum_{h>H}\frac1{h^2}
    \ll \frac1{wH}
    =w,
\]
since $w=H^{-1/2}$. Combining the two bounds, we obtain for
each factor
\begin{equation} \label{averaged_bound}
    \frac1{\pi(x;a_0,Q_0)}
    \sum_{\substack{p\le x\\p\equiv a_0\bmod Q_0}}
    \Big|F\Big(\frac{p}{D}\Big)-P\Big(\frac{p}{D}\Big)\Big|
    \ll (\log x)(w+e^{-T}).
\end{equation}

Now put $s=u+2$, the number of factors in the original
product in~\eqref{initial_product}.
Denote their original values at $p$ by $A_1(p),\ldots,A_s(p)$
and their truncated approximations by $B_1(p),\ldots,B_s(p)$.
By definition,
\[
    \mathcal E(p)=\prod_{j=1}^s A_j(p)-\prod_{j=1}^s B_j(p).
\]
All these factors are bounded by some constant $C_{\bm q}$.
For the $B_j(p)$, this follows from the fact that the smoothed
functions are bounded and their Fourier tails are $O(w)$.
Applying the telescoping identity~\cite[Lemma~5.4]{MS26}, we obtain
\[
    |\mathcal E(p)|
    \le C_{\bm q}^{s-1}\sum_{j=1}^s|A_j(p)-B_j(p)|.
\]
Averaging this inequality over primes and
applying~\eqref{averaged_bound} to each difference, we obtain
\[
    \frac1{\pi(x;a_0,Q_0)}
    \sum_{\substack{p\le x\\p\equiv a_0\bmod Q_0}}|\mathcal E(p)|
    \ll sC_{\bm q}^{\,s}(\log x)(w+e^{-T})
    \ll \exp\Big(-\frac13(\log\log x)^3\Big),
\]
since $s=u+2\ll\log\log x$, $w\le e^{-(\log\log x)^3/2}$
and $T=(\log\log x)^6$. The same bound holds for the first
sum in~\eqref{central_one_two}, where there are only $s=u+1$
factors.

We now estimate the contribution of the Fourier expansion.
Fix a frequency $h$ at position $m$, a frequency $h'$ at the
specified ``near'' position $v$, and frequencies $h_b$ at the
``far'' positions $w_b$, $1\le b\le u$.
Multiplying the corresponding exponentials gives
\[
    e\Big(\frac{hp}{D_m}\Big)e\Big(\frac{h'p}{D_v}\Big)
    \prod_{b=1}^u e\Big(\frac{h_bp}{D_{w_b}}\Big)
    =e(p\theta),
\]
where
\[
    \theta=
    \underbrace{\frac{h}{D_m}+\frac{h'}{D_v}}_{\theta_0}
    +\underbrace{\sum_{b=1}^u\frac{h_b}{D_{w_b}}}_{\theta_{\rm far}}.
\]
Thus, we are led to estimating sums of the form
\[
    \frac1{\pi(x;a_0,Q_0)}
    \sum_{\substack{p\le x\\p\equiv a_0\bmod Q_0}}e(p\theta).
\]
For the first sum in~\eqref{central_one_two}, the term
$\frac{h'}{D_v}$ is absent. For the second sum, every nonzero
term in the Fourier expansion satisfies $0<|h|,|h'|\le H$,
$q_{i_m}\nmid h$ and $q_{i_v}\nmid h'$.
For the ``far'' frequencies, we only need the bound
\[
    |\theta_{\rm far}|
    \le\sum_{b=1}^u\frac{|h_b|}{D_{w_b}}
    \le\frac{2RH e^{-T}}{D_m}.
\]
We will show that this is negligible compared with $|\theta_0|$.

It remains to bound $|\theta_0|$ from below.
For the first sum in~\eqref{central_one_two}, we have
$|\theta_0|=\frac{|h|}{D_m}\ge\frac1{D_m}$.
For the second sum, suppose first that $i_m=i_v$.
If $D_v>2HD_m$, then
\[
    |\theta_0|\ge\frac1{D_m}-\frac{H}{D_v}
    \ge\frac1{2D_m}.
\]
Otherwise, $D_v\le2HD_m$ and
\[
    D_v\theta_0=h\cdot\frac{D_v}{D_m}+h'
    \not\equiv0\pmod{q_{i_m}},
\]
since $\frac{D_v}{D_m}$ is a positive power of $q_{i_m}$,
whereas $q_{i_m}\nmid h'$. Hence,
\[
    |\theta_0|\ge\frac1{D_v}\ge\frac1{2HD_m}.
\]

Finally, if $i_m\ne i_v$, we apply~\cite[Lemma~8.3]{MS26} to
the fractions $\frac{h}{q_{i_m}^{j_m+1}}$ and
$\frac{h'}{q_{i_v}^{j_v+1}}$. Since $j_m+1,j_v+1\ll\log x$,
we obtain
\[
    |\theta_0|
    \ge \max\Big(\frac{|h|}{D_m},\frac{|h'|}{D_v}\Big)
    \exp\big(-C_{\bm q}\log(2H)\log\log x\big)
    \ge \frac{\exp(-C'_{\bm q}(\log\log x)^4)}{D_m}.
\]
The last bound holds in all the preceding cases as well.
Since $T=(\log\log x)^6$, $\log H\ll(\log\log x)^3$ and
$R\ll\log\log x$, for sufficiently large $x$ we have
\[
    2RH e^{-T}
    \le\frac12\exp\big(-C'_{\bm q}(\log\log x)^4\big).
\]
Consequently, $|\theta_{\rm far}|\le\frac{|\theta_0|}{2}$.
Using the fact that $e^T\le D_t\le xe^{-T}$ for every
retained position $t$, we conclude that
\[
    \frac{e^{T/2}}{x}
    \le \frac{\exp\big(-C'_{\bm q}(\log\log x)^4\big)}{2D_m}
    \le |\theta|
    \le (2R+2)He^{-T}
    \le e^{-T/2}.
\]

Next, applying~\cite[Lemma~8.4]{MS26} together with partial summation, we obtain
\[
    \frac1{\pi(x;a_0,Q_0)}
    \bigg|\sum_{\substack{p\le x\\p\equiv a_0\bmod Q_0}}
    e(p\theta)\bigg|
    \ll \exp(-cT)
    \qquad\text{for}\qquad
    \frac{e^{T/2}}{x}\le|\theta|\le e^{-T/2}
\] and some absolute $c>0$. It remains to sum this estimate over all the Fourier frequencies
and all the terms arising from the Taylor expansion.
First, recalling that $c_t(0)=0$ and
$|c_t(h)|\ll_{\bm q}|h|^{-1}$ for $h\ne0$, we have
\[
    \sum_{|h|\le H}|c_t(h)|
    \ll_{\bm q}\sum_{1\le h\le H}\frac1h
    \ll_{\bm q}1+\log H.
\]
Consequently, for each fixed $u<2R$ and each ordered choice
of the ``far'' positions $w_1,\ldots,w_u$, the contribution
of the corresponding Fourier expansion is bounded by
\begin{multline*}
    \sum_{\substack{|h|,|h'|\le H\\
                     |h_1|,\ldots,|h_u|\le H}}
    |c_m(h)||c_v(h')|\prod_{b=1}^u|c_{w_b}(h_b)|
    \frac1{\pi(x;a_0,Q_0)}
    \bigg|\sum_{\substack{p\le x\\p\equiv a_0\bmod Q_0}}
    e(p\theta)\bigg|\\
    \ll
    \exp(-cT)
    \bigg(\sum_{|h|\le H}|c_m(h)|\bigg)
    \bigg(\sum_{|h'|\le H}|c_v(h')|\bigg)
    \prod_{b=1}^u
    \bigg(\sum_{|h_b|\le H}|c_{w_b}(h_b)|\bigg)\\
    \le
    \exp(-cT)\big(C_{\bm q}(1+\log H)\big)^{u+2}
    \le
    \exp\big(O((\log\log x)^2)-cT\big),
\end{multline*}
where we used $u<2R\ll\log\log x$ and
$\log H\ll(\log\log x)^3$. The same bound holds for the
first sum in~\eqref{central_one_two}, where the factor
corresponding to position $v$ is absent.

Adding the contribution of $\mathcal E(p)$ estimated above,
we obtain, for each such choice of $u$ and $w_1,\ldots,w_u$,
the bound
\[
    \ll
    \exp\Big(-\frac13(\log\log x)^3\Big)
    +\exp\big(O((\log\log x)^2)-cT\big).
\]
Finally, recalling from~\eqref{to_recall} that the sum of the
absolute values of the coefficients arising from the Taylor
expansion is bounded by
\[
    \sum_{u=0}^{2R-1}
    \frac{(2\pi M\lambda)^u}{u!}
    \le \exp\big(O((\log\log x)^2)\big),
\]
and adding the contribution of the Taylor remainder,
we obtain the following bound for each of the two sums
in~\eqref{central_one_two}:
\[
    \ll
    \frac1{(\log x)^6}
    +\exp\Big(O((\log\log x)^2)-\frac13(\log\log x)^3\Big)
    +\exp\Big(O((\log\log x)^2)-cT\Big)
    \ll\frac1{(\log x)^4},
\]
which completes the proof.


\subsection{Deduction of Theorem~\ref{thm_integers}}
The proof is almost identical to that of Theorem~\ref{thm_primes},
with the sums over $p\le x$ replaced by sums over $n\le x$.
The necessary minor arc bound can be found
in~\cite[Proposition~3]{Drmota_01} (the restriction $a_0 \bmod Q_0$ can be removed by additive orthogonality).

For the major arcs, we need the analogue of
Lemma~\ref{central_digits_major_arc} with the same right-hand
side and with the left-hand side given by
\[
    \frac{Q_0}{x}
    \sum_{\substack{1\le n\le x\\n\equiv a_0\bmod Q_0}}
        e\big(\bm{\alpha}\cdot\bm{s}^{\ast}(n)\big).
\]
We apply the same decomposition into ``near'' and ``far'' digit
positions $(j,i)$. At the last step, the exponential sum over
primes is replaced by a geometric sum. Indeed, writing
$n=a_0+Q_0m$, we obtain
\[
    \frac{Q_0}{x}
    \bigg|\sum_{\substack{1\le n\le x\\n\equiv a_0\bmod Q_0}}
        e(n\theta)\bigg|
    \ll \frac{Q_0}{x\norm{Q_0\theta}}
    = \frac{1}{x|\theta|}
    \le e^{-T/2}
    \qquad\text{for}\qquad
    \frac{e^{T/2}}{x}\le|\theta|\le e^{-T/2},
\]
since $Q_0e^{-T/2}<\frac12$ for all sufficiently large $x$.

The Gaussian integrals are the same as in the prime case.
The factor $\pi(x;a_0,Q_0)$ is now replaced by
$\frac{x}{Q_0}+O(1)$, yielding the desired factor
$x\frac{\prod_{i=1}^r d_i}{Q_0}$ in the main term.


\subsection{Optimality of the error terms}

We now briefly show that, with the main terms as stated, the power of $\log x$ in the error terms in Theorems~\ref{thm_integers} and~\ref{thm_primes} cannot be improved uniformly in $k_1,\ldots,k_r$. For simplicity, we give the argument for $\mathcal A=\N$ and a single base ($r=1$). The idea is to show that the hypothetical
formula
\begin{equation}\label{impossible_improvement}
    \#\{1\le n\le x:s_q(n)=k\}
    =
    x\frac{\exp(
        -\frac{(k-\mu_q\log_q x)^2}{2\sigma_q^2\log_q x})}
    {\sqrt{2\pi\sigma_q^2\log_q x}}
    +O\Big(\frac{x}{(\log x)^{1+\delta}}\Big),
\end{equation}
holding uniformly for all integers $k\ge0$ and some fixed
$\delta>0$, would imply that
\begin{equation}\label{impossible_formula}
    \frac1x\sum_{1\le n\le x}s_q(n)=\mu_q\log_q x+o(1).
\end{equation}
First we show why~\eqref{impossible_formula} is impossible. Take
$x=q^m+q^{m-1}$. Since
\[
    \sum_{0\le n<q^m}s_q(n)=q^m m\mu_q,
    \qquad
    s_q(q^m+n)=1+s_q(n)\quad(0\le n<q^{m-1}),
\]
and $s_q(x)=2$, we obtain
\[
    \frac1x\sum_{1\le n\le x}s_q(n)
    =\frac{q^m m\mu_q+q^{m-1}(1+(m-1)\mu_q)+2}
            {q^m+q^{m-1}}
    =m\mu_q+\frac{1-\mu_q}{q+1}+o(1),
\]
whereas~\eqref{impossible_formula} would give
\[
    m\mu_q+\mu_q\log_q \Big( 1+\frac{1}{q} \Big)+o(1),
\] which is clearly different.

It therefore remains to deduce~\eqref{impossible_formula}
from~\eqref{impossible_improvement}. Put
\[
    L:=\log x,\qquad M:=\mu_q\log_q x,\qquad
    V:=\sigma_q^2\log_q x,\qquad B:=C\sqrt{L\log L},
\]
where $C>0$ is a sufficiently large constant.
Multiplying \eqref{impossible_improvement} by $\frac{k-M}{x}$ and summing over $|k-M|\le B$, we obtain
\begin{equation} \label{optimality_central}
    \frac1x\sum_{\substack{1\le n\le x\\|s_q(n)-M|\le B}}
        (s_q(n)-M)
    =
    \sum_{|k-M|\le B}
        \frac{k-M}{\sqrt{2\pi V}}
        \exp\Big(-\frac{(k-M)^2}{2V}\Big)
    +O\Big(\frac{B^2}{L^{1+\delta}}\Big).
\end{equation} 

Here the error is $\ll L^{-\delta}\log L=o(1)$.
Extending the Gaussian sum on the right-hand side
of~\eqref{optimality_central} to all $k\in\mathbb Z$ costs
$O(\sqrt V\exp(-\frac{(B-1)^2}{2V}))=o(1)$.
By Poisson summation, the resulting sum is
\[
    \sum_{k\in\mathbb Z}
        \frac{k-M}{\sqrt{2\pi V}}
        \exp\Big(-\frac{(k-M)^2}{2V}\Big)
    \ll V\sum_{h\ne0}|h|\exp(-2\pi^2 Vh^2)
    =o(1),
\]
since the zero Fourier coefficient vanishes.
Finally, applying our earlier moment estimate on the complete
block $0\le n<q^J$, with $J=1+\lfloor\log_q x\rfloor$
and $R=\lceil\log L\rceil$, we obtain
\[
    \frac1x\sum_{\substack{1\le n\le x\\|s_q(n)-M|>B}}
        |s_q(n)-M|
    \le \frac{B^{1-2R}}{x}
        \sum_{1\le n\le x}|s_q(n)-M|^{2R}
    \ll B\Big(\frac{C_q RL}{B^2}\Big)^R
    =o(1),
\]
upon choosing $C$ sufficiently large. Here we used
$q^J\ll x$ and $J\mu_q-M=O(1)$.
Together with~\eqref{optimality_central}, this
proves~\eqref{impossible_formula}.

We mention finally that this argument extends readily to several bases by applying Poisson summation separately on each admissible residue class. For primes, the analogue
of~\eqref{impossible_formula} can similarly be ruled out by
observing that the mean of the last digit differs from that of
the other digits. Indeed, for $x=q^m-1$, it follows
from~\cite[p.~174, (7)]{HK08} that
\[
    \frac1x\sum_{p\le x}s_q(p)\log p
    =\frac q2+(m-1)\mu_q+o(1)
    =\mu_q\log_q x+\frac12+o(1),
\]
whereas the prime analogue of~\eqref{impossible_formula} would
imply, by partial summation, that the left-hand side is
$\mu_q\log_q x+o(1)$.

	\bibliographystyle{abbrv}
	\bibliography{bibliography}
	
\end{document}